\documentclass[11pt]{article}

\usepackage[utf8]{inputenc}
\usepackage[T1]{fontenc}
\usepackage{mathpazo}
\usepackage{microtype}

\RequirePackage[english]{babel}

\RequirePackage[a4paper,margin=2.5cm]{geometry}
\RequirePackage[skip=3.5pt]{parskip}
\usepackage{needspace}

\usepackage{xcolor}
\definecolor{cblue}{RGB}{0,70,140}
\definecolor{cgreen}{RGB}{100,140,0}
\definecolor{cred}{RGB}{190,10,50}

\usepackage[shortlabels]{enumitem}
\setlist{itemsep=0ex,topsep=0ex,parsep=0.4ex}

\usepackage{amsmath,amsfonts,amssymb,amsthm,mathtools}

\usepackage[hyphens]{url}
\usepackage[colorlinks]{hyperref}
\hypersetup{citecolor=cgreen,linkcolor=cblue,urlcolor=cblue,
    pdftitle={Hadwiger}}
\usepackage[capitalise,nameinlink,noabbrev,compress]{cleveref}

\theoremstyle{plain}
\newtheorem{theorem}{Theorem}[section]
\newtheorem{lemma}[theorem]{Lemma}

\theoremstyle{definition}

\newcommand{\affiliation}{\footnote}
\makeatletter
\def\@fnsymbol#1{\ensuremath{\ifcase#1\or *\or \dagger\or \ddagger\or \mathsection\or \|\or **\or \dagger\dagger \or \ddagger\ddagger \else\@ctrerr\fi}}
\makeatother

\makeatletter
\renewenvironment{proof}[1][\proofname]
{\par\pushQED{\qed}
	\normalfont\topsep6\p@\@plus6\p@\relax\trivlist
	\item[\hskip\labelsep\bfseries#1\@addpunct{.}]
	\ignorespaces}
{\popQED\endtrivlist\@endpefalse}
\makeatother

\let\emptyset\varnothing

\title{Good news for chordal partitions}

\date{}
\author{
W. Cames van Batenburg\affiliation{D\'epartement d'Informatique, Universit\'e libre de Bruxelles, Belgium (\textsf{\href{mailto:w.p.s.camesvanbatenburg@gmail.com}{w.p.s.camesvanbatenburg@gmail.com}}). Supported by the Belgian National Fund for Scientific Research (FNRS).}}

\begin{document}
\maketitle

\begin{abstract}

We prove that every triangle-free graph with no $K_{h+1}$-minor is $2h$-colourable. The same method yields that every graph with no $K_{h+1}$-minor is $3h$-colourable. 

\end{abstract}

\section*{Pre-introduction}
While preparing this manuscript~\cite{CamHadwiger26}, Sergey Norin~\cite{norin2026colours} posted almost the same result for general graphs on arXiv via essentially the same method, namely that every $K_{h+1}$-minor-free graph is $(3h-2)$-colourable. An important difference in the exposition is that here we use chordal decompositions.
David Wood~\cite{wood2026} wrote a follow-up paper 
that also uses the chordal decomposition perspective. See the remarks at the end for more details.
\section{Introduction}

 The \emph{Hadwiger number} $h(G)$ of a graph $G$ is the largest integer $t$ such that $K_t$ is a minor of $G$. We write $h=h(G)$ for short.
Envisioning a generalization of the $4$-colour theorem for planar graphs, Hadwiger~\cite{hadwiger1943klassifikation} famously conjectured that every graph admits a proper $h$-colouring. 
For several decades, the best upper bound on the chromatic number was $O(h \sqrt{\log h})$ due to Kostochka~\cite{kostochka1984lower} and Thomason~\cite{thomason1984extremal}, arising from bounds in terms of degeneracy.  This is the best one can obtain via degeneracy alone~\cite{kostochka1982minimum,thomason1984extremal}. In 2019, Norin, Postle and Song~\cite{norin2023breaking} finally broke this degeneracy barrier, which led to a series of papers~\cite{norin2023connectivity, postle2020further}, culminating in an $O(h\log \log h)$ upper bound by Delcourt and Postle~\cite{delcourt2025reducing}. Then in 2026, artificial intelligence spawned several further improvements in quick succession~\cite{liu2026halfway,lin2026coloring,liu2026beyond}.  Norin and Steiner~\cite{norin2026proof} proved the Linear Hadwiger conjecture, an $O(h)$ upper bound, quickly followed by a disproof of Hadwiger's conjecture by OpenAI~\cite{openai2026counterexample}, later refined to an asymptotic lower bound of $(3/2 -o(1)) h$ by~\cite{ryan2026duchet}.  The hidden constant in the linear bound of Steiner and Norin was huge, which has since unleashed a race to the bottom, in some literal sense~\cite{wood2026tweaking,postle2026every,peng2026explicit}. 
Until very recently, the state of the art was that every graph is $30h$-colourable~\cite{oum2026every}, due to Oum, Postle and Wood. These proofs build upon an impressive collection of machinery that has been developed over the past decade. 

In contrast, this short note is self-contained and inspired by an older approach. In one of the most beautiful papers in graph theory, Reed and Seymour~\cite{reed1998fractional} proved that every graph $G$ has \emph{fractional} chromatic number at most $2 h(G)$. Important aspects of their proof are chordal decompositions and an analysis of paths of odd and even length.  Reed and Seymour showed that every graph admits a chordal decomposition such that every branch set is a so-called \emph{egg}, a subgraph that admits a large (weighted) independent set. They speculated that their proof might be adapted to the integral setting by replacing their eggs with bipartite graphs, which would imply that every graph is $2h(G)$-colourable. This hope was destroyed~\footnote{Hence the title of their paper, \emph{Bad news for chordal partitions}.} by Scott, Seymour and Wood~\cite{scott2019bad}, who showed that there are graphs for which every chordal decomposition has branch sets with arbitrarily large chromatic number.

Nevertheless, the author has long believed that a variation on the chordal decomposition could still play some role. Rather than using a single chordal decomposition whose parts all have low chromatic number, we construct three chordal decompositions that each colour only part of the graph. This leads to the following result that is optimal up to a factor $2$.

\begin{theorem}\label{thm:bound}


Every graph $G$ has chromatic number at most $3 h(G)$.

\end{theorem}

K\"uhn and Osthus~\cite{kuhn2003minors} used a ball packing argument (which they credit to Mader) to show that Hadwiger's conjecture holds for all graphs with girth at least $19$, and for all $C_4$-free graphs of sufficiently large chromatic number. Their method is in essence a degeneracy argument, as it uses the girth constraints to find a minor with large minimum degree (much larger than the minimum degree of the underlying graph), and from there a large clique minor. Attempts to adapt this method to triangle-free graphs hit a hard limit: such graphs 
do not necessarily admit minors with large minimum degree. This motivates the study of Hadwiger's conjecture for triangle-free graphs.  Via the same method, in this case using two instead of three chordal decompositions, we show that we can get within an asymptotic factor $2$.

\begin{theorem}\label{thm:triangle}

Every triangle-free graph $G$ has chromatic number at most $2h(G)$.

\end{theorem}

On the lower bound side, Dvo\v{r}\'ak and Kawarabyashi~\cite{dvorak2017triangle} constructed triangle-free graphs $G$ with chromatic number $\ge \lceil \frac{t(G)+3}{2}\rceil$, where $t(G)$ denotes the treewidth of $G$. Since $ t(G) \ge h(G)-1$ for every graph $G$, Theorem~\ref{thm:triangle} is optimal up to an asymptotic factor at most $4$. The intuition that $2h(G)$ forms a natural barrier has been reinforced by work on the lower bound side by Steiner~\cite{steiner2022improved}, who showed that there exist graphs $G$ with \emph{list} chromatic number at least $\ge (2-o(1)) h(G)$.  It will be interesting to see if the method can be generalized to list colouring.

\section{Three chordal decompositions}

For $X\subseteq V(G)$, we denote by $G[X]$ the subgraph of $G$ induced by $X$. We call $X$ \emph{connected} if $G[X]$ is connected and \emph{independent} if $G[X]$ has no edges. Two sets \emph{meet} if their intersection is non-empty, and \emph{avoid} each other otherwise. Two disjoint vertex sets \emph{touch} if at least one edge joins them. A graph is \emph{chordal} if it has no induced cycle of length at least four. Equivalently, a graph is chordal if its vertices admit an ordering in which the earlier neighbours of each vertex are pairwise adjacent.
For a partition $\mathcal P$ of $V(G)$, the \emph{quotient} $G/\mathcal P$ is the graph with vertex set $\mathcal P$ in which two distinct parts are adjacent if and only if they touch. Note that if every part of $\mathcal{P}$ is connected, then $G / \mathcal{P}$ is a minor of $G$. We call $\mathcal P$ a \emph{chordal decomposition} of $G$ if $G[X]$ is connected for every $X\in\mathcal P$ and $G/\mathcal P$ is chordal.

Theorem~\ref{thm:bound} will follow from the stronger statement Theorem~\ref{thm:three} below. 

\begin{theorem}\label{thm:three}
For every graph $G$ there exist three chordal decompositions $\mathcal P_1,\mathcal P_2,\mathcal P_3$ of $G$ and pairwise disjoint sets $V_1,V_2,V_3$ with union $V(G)$ such that for every $i\in \{1,2,3\}$, $$X\cap V_i\text{ is independent for every }X\in\mathcal P_i.$$
\end{theorem}

To construct the partitions $\mathcal P_1,\mathcal P_2,\mathcal P_3$, we initalize them to be empty and then at each step we will select a connected set $D$ in the subgraph that has not yet been covered by the partitions. In each partition we will either make $D$ a new part or add it to an existing part. These choices correspond to (a) and (b) in the lemma below.

\begin{lemma}\label{lem:three}
Let $F$ be a connected graph and let $\mathcal F_1,\mathcal F_2,\mathcal F_3$ be three families of non-empty subsets of $V(F)$, any family possibly empty. There is a non-empty connected set $D\subseteq V(F)$ such that $F[D]$ has a proper $3$-colouring with colour classes $D_1,D_2,D_3$, possibly empty, satisfying at least one of the following for each $i$.
\begin{enumerate}[label=\textup{(\alph*)}]
    \item Every member of $\mathcal F_i$ meets $D$.
    \item Some member of $\mathcal F_i$ meets $D$ but avoids $D_i$.
\end{enumerate}
\end{lemma}
\begin{proof}
We call the three colours to be used on $D_1,D_2,D_3$ red, blue and green, and we also refer to the sets in the families $\mathcal F_1, \mathcal F_2$ and $\mathcal F_3$ as red, blue and green, respectively. We may assume that each family is non-empty, since replacing an empty family by $\{V(F)\}$ does not affect (a).

Grow a connected set $W$ one vertex at a time, stopping as soon as it meets every set in all three families. Some set, say a red set, meets $W$ only in the last added vertex $r$.

Starting with $r$, grow a connected set $T \subseteq W$ in the same way, stopping as soon as it meets every blue and green set. Some set, say blue, meets $T$ only in the last added vertex $s$.

Let $P$ be a shortest $s$--$r$ path in $F[T]$, possibly of length zero. Colour its vertices alternately green and blue, starting with green at $s$. Since $r$ is not red and $s$ is not blue, taking $D=V(P)$ satisfies (b) for red and blue. If $V(P)$ meets every green set, then it satisfies (a) for green and we are done.

Otherwise, let $A$ be a green set disjoint from $V(P)$. Since $T$ meets $A$, there is a shortest path $x_0,\ldots,x_k$ in $F[T]$ from $V(P)$ to $A \cap T$. By minimality, only $x_k$ lies in $A$, and no $x_j$ with $j \geq 2$ has a neighbour on $P$.
Now take $D = V(P) \cup \{x_1,\ldots,x_k\}$ instead and colour $x_1,\ldots,x_k$ alternately red and blue, starting with red at $x_1$. This colouring is proper, since both paths are induced and no vertex of $P$ is red.
Because $D\subseteq T\subseteq W$, the chosen red and blue sets still meet $D$ only in $r$ and $s$, respectively. Also $A\cap D=\{x_k\}$. As $r$ is not red, $s$ is not blue and $x_k$ is not green, (b) holds for all three
families.
\end{proof}

\begin{proof}[Proof of Theorem~\ref{thm:three}]
Initially all sets and partitions are empty. We extend them in stages, until they partition the whole of $V(G)$.
At each stage, each $\mathcal P_i$ partitions the current set $S=V_1\mathbin{\dot\cup}V_2 \mathbin{\dot\cup}V_3$ into connected sets $X$ with $X\cap V_i$ independent.
We order the parts as they are added and maintain the following two properties in each quotient $G[S] /  \mathcal P_i$.\begin{enumerate}[label=\textup{(\roman*)}] \item The earlier neighbours of each part are pairwise adjacent, and \item For each component of $G-S$, the parts touching it are pairwise adjacent. \end{enumerate}

Suppose that $S\neq V(G)$ and let $C$ be the vertex set of a component of $G-S$. For a part $X$ of any partition, let $C_X:=C\cap N(X)$ be the set of vertices of $C$ with a neighbour in $X$. Apply Lemma~\ref{lem:three} to $F=G[C]$, taking for $\mathcal F_i$ the non-empty sets $C_X$ with $X\in\mathcal P_i$. This guarantees the existence of a non-empty connected set $D\subseteq C$ such that $G[D]$ has a proper colouring with colour classes $D_1,D_2,D_3$,  such that for each $i$ at least one of the following holds.
\begin{enumerate}[label=\textup{(\alph*)}]
    \item $D$ meets every non-empty set $C_X$ with $X \in \mathcal P_i$.
    \item  $C_X$ meets $D$ but avoids $D_i$, for some $X \in \mathcal P_i$.
\end{enumerate}

We now extend the sets and partitions. For the sets, simply add $D_i$ to $V_i$ for each $i$. And for each  $i$, extend the partition $\mathcal P_i$ to $S\cup D$ in one of the following two ways, depending on whether (a) or (b) holds.
\begin{enumerate}[label=\textup{(\alph*)}]
    \item In this case, append $D$ as a new part. Its neighbours are precisely the
    parts touching $C$, which are pairwise adjacent by (ii), so property (i) is preserved.
    \item In this case, choose $X\in\mathcal P_i$ with $D\cap C_X\neq\emptyset$ and $D_i\cap C_X=\emptyset$. Replace $X$ by $X\cup D$, retaining its place in the order. The union is connected and $D_i$ has no neighbour in $X$. Every other part touching $D$ already touched $X$ by (ii), since both touched $C$. Thus no adjacency in the quotient changes, so property (i) is preserved.
    
\end{enumerate}
The set $D_i$ is independent, and in (b) it has no edges to $X\cap V_i$, so the independence condition holds.

Finally, to see that property (ii) is preserved as well, consider the clique of parts touching $C$. In (a) we add $D$ to this clique, and in (b) we replace $X$ by $X\cup D$. Each component of $G[C\setminus D]$ can touch only parts in the resulting clique. The other components of $G-S$ have no edges to $D$.
Since $D\neq\emptyset$, eventually $S=V(G)$. Each quotient is chordal, since the last part on an induced cycle of length at least four would have two non-adjacent earlier neighbours, contradicting (i).
\end{proof}

\begin{proof}[Proof of Theorem~\ref{thm:bound}]
Each quotient $G/P_i$ is a minor of $G$.
By (i) each part and its earlier neighbours form a clique of size at most $h(G)$. Hence we can colour the quotients greedily in the order of construction from disjoint palettes of $h(G)$ colours each. Give each vertex of $V_i$ the colour of its part in $\mathcal P_i$. Since the palettes are disjoint, it suffices to check edges within $V_i$.
Their ends lie in distinct parts by Theorem~\ref{thm:three}, hence in adjacent parts of $G/\mathcal P_i$, and so receive different colours.
\end{proof}

\section{Triangle-free graphs}\label{sec:two}

\begin{theorem}\label{thm:two}
For every triangle-free graph $G$ there exist two chordal decompositions $\mathcal P_1,\mathcal P_2$ of $G$ and disjoint sets $V_1,V_2$ with union $V(G)$ such that for every $i\in \{1,2\}$,
$$X\cap V_i\text{ is independent for every }X\in\mathcal P_i.$$

In particular, $\chi(G)\leq 2h(G)$.
\end{theorem}

The main difference with the previous section is Lemma~\ref{lem:two}, a two-colour analogue of Lemma~\ref{lem:three} that holds for
triangle-free graphs. To prove it we first need the following auxiliary lemma, which will be used to find an induced path of odd length whose endpoints lie in distinct colour classes.

\begin{lemma}\label{lem:parity}
Let $J$ be a connected non-bipartite triangle-free graph and let $r\in V(J)$. Then there exists a vertex $s\neq r$ such that $J-s$ is connected and there are two induced $r$--$s$ paths in $J$ of opposite parities.
\end{lemma}

\begin{proof}
Some edge $xy$ has both ends at the same distance $k$ from $r$, since
otherwise the parity of the distance from $r$ gives a bipartition. A shortest $r$--$y$ path and a shortest $r$--$x$ path followed by $xy$ have lengths $k$ and $k+1$. Both are induced, since the only possible chord would join $y$ to the predecessor of $x$, giving a triangle.

Among the vertices joined to $r$ by two induced paths of opposite parities, choose $s$ farthest from $r$. If $J-s$ is disconnected, take a neighbour $t$ of $s$ in a component of $J-s$ not containing $r$. Both paths extend via $st$ and remain induced, but $t$ is farther from $r$ than $s$, a contradiction.
\end{proof}

\begin{lemma}\label{lem:two}
Let $F$ be a connected triangle-free graph and let
$\mathcal F_1,\mathcal F_2$ be two families of non-empty subsets of
$V(F)$, either family possibly empty. There is a non-empty connected
set $D\subseteq V(F)$ such that $F[D]$ has a proper $2$-colouring with
colour classes $D_1,D_2$, possibly empty, satisfying at least one of
the following for each $i$.
\begin{enumerate}[label=\textup{(\alph*)}]
    \item Every member of $\mathcal F_i$ meets $D$.
    \item Some member of $\mathcal F_i$ meets $D$ but avoids $D_i$.
\end{enumerate}
\end{lemma}

\begin{proof}
Grow a connected set $W$ one vertex at a time until it meets every member of both families. If $F[W]$ is bipartite, $D=W$ gives (a) for both families.

Otherwise some member of one family, say $\mathcal F_1$, meets $W$
only in the last added vertex $r$. Choose an
inclusion-minimal connected set $T\subseteq W$ containing $r$ and meeting every member of $\mathcal F_2$. If $F[T]$ is bipartite, take $D=T$ with $r\in D_2$. This gives (b) for $i=1$ and (a) for $i=2$.

Otherwise Lemma~\ref{lem:parity} gives an induced path of odd length in
$F[T]$ from $r$ to a vertex $s$ such that $F[T]-s$ is connected.
Since $T\setminus\{s\}$ still contains $r$, minimality of $T$ implies
that some member of $\mathcal F_2$ meets $T$ only in $s$. Take $D$ to be the vertex set of the path. Since the path is induced it admits a $2$-colouring, say with colour classes $D_1$ and $D_2$. Since the path is odd, we can put $r\in D_2$ and $s\in D_1$, giving (b) for both families.
\end{proof}

\begin{proof}[Proof of Theorem~\ref{thm:two}]
Repeat the construction of Theorem~\ref{thm:three} with two partitions $\mathcal P_1,\mathcal P_2$. At each step $G[C]$ is non-empty, connected and triangle-free. Apply Lemma~\ref{lem:two} to $F=G[C]$, taking for $\mathcal F_i$ the non-empty sets $C_X$ with $X\in\mathcal P_i$.
For $i=1,2$, add $D_i$ to $V_i$. If case (a) holds for $i$, append $D$ to $\mathcal P_i$ as a new part.
Otherwise case (b) applies, choose $X\in\mathcal P_i$ for which $C_X$ meets $D$ but avoids $D_i$, and replace $X$ by $X\cup D$. As before,
these operations preserve independence and properties (i) and (ii). Thus both quotients are chordal. Colouring them from disjoint palettes as in the proof of Theorem~\ref{thm:bound} gives chromatic number at most $2h(G)$.
\end{proof}

\subsection*{Where do we need triangle-freeness?}
The only direct use of triangle-freeness is in the proof of Lemma~\ref{lem:parity}. To see that the lemma can fail, let $J$ be a triangle $xyz$ with a leaf $r$ attached to $x$. The only vertices $s\neq r$ for which $J-s$ is connected are $y$ and $z$. For either choice, the path $rxs$ has length two and the path through the third vertex of the triangle has the chord $xs$. Thus neither choice gives an induced $r$--$s$ path of odd length. The consequence Lemma~\ref{lem:two} can fail as well if triangles are allowed, due to e.g. two triangles joined by a path of length two and families $\mathcal F_1=\{\{a\},\{b\}\}$ and $\mathcal F_2=\{\{c\},\{d\}\}$. Nevertheless it will be interesting to determine for which graph classes Theorem~\ref{thm:two} still holds. In other words, when do two chordal decompositions suffice to establish chromatic number at most $2 h(G)$?  

\subsection*{Bull-free graphs}
 A \emph{bull} is a triangle with two pendant edges attached to distinct vertices, and a bull-free graph contains no bull as an induced subgraph. We remark that Theorem~\ref{thm:two} also holds for bull-free graphs, thus strengthening the result for triangle-free graphs.
We sketch the argument. In the proof of Lemma~\ref{lem:two}, suppose that $F[T]$ contains a triangle $abc$, chosen so that the distance from $r$ to
$a$ is minimum over all vertices of all triangles in $F[T]$. Since no triangle in a connected bull-free graph contains two cut vertices, we may assume that $b$ is not a cut vertex of $F[T]$.
If $a=r$, then $rb$ is the desired induced odd path. Otherwise, the predecessor of $a$ on a shortest $r$--$a$ path in $F[T]$ is adjacent to neither $b$ nor $c$. By minimality of $T$, some member of $\mathcal F_2$ meets $T$ only in $b$. Since in our application this member is of the form $C_X$, there is a vertex of $X$ whose only neighbour in $T$ is $b$. Together with the triangle and the predecessor of $a$, this vertex induces a bull, contradiction.

\section*{AI declaration and more}
Substantial AI-assistance from ChatGPT 6.3 Astra was used for both the proof and the write-up.  The proof was discovered by urging the model to adapt the paper of Reed and Seymour (this required some persuasion) by focusing on their analysis of odd and even paths. On December 14th this led to a  $\le 2h$ proof for triangle-free graphs that was short yet hard to follow, using an obscure induction and omitting details. After several rewrites and fruitless requests to remove the triangle-freeness condition, the model was asked to use terminology closer to that of Reed and Seymour. This revealed the underlying chordal decomposition structure. From there it was possible to guess the result for general graphs via three chordal decompositions, which the model promptly produced on December 16th. On December 17th, the preprint of Sergey Norin~\cite{norin2026colours} came out. As the current presentation is different, puts focus on the chordal decomposition perspective and obtains a better bound for the triangle-free case, it may still have some value. Up to minor changes, this manuscript (submitted to arXiv) is the version~\cite{CamHadwiger26} that was made public on the author's GitHub on December 17th. On the same day, David Wood~\cite{wood2026} also posted a manuscript on GitHub with his adaptation of Norin's proof from the chordal partition perspective, including a generalization of the factor $3$ upper bound to the odd Hadwiger number, and a factor $2$ upper bound for colourings with clustering $\le 2$. Just before also uploading this manuscript to arXiv, on December 30th, a $63$-page preprint of Jiaxi Nie~\cite{2026nie} appeared with a technical AI-discovered proof that $K_{h+1}$-minor-free graphs  are $\left(\frac{3+\sqrt{2}}{2}+o(1)\right)h$-list colourable.

\bibliographystyle{habbrv}
\bibliography{bib}

\end{document}